\documentclass[a4paper,11pt,reqno]{amsart}
\usepackage{amsmath,amsthm,amsfonts,amssymb,mathtools}
\usepackage{tikz-cd}
\usepackage[T1]{fontenc}
\usepackage[utf8]{inputenc}
\usepackage{palatino}

\theoremstyle{definition}
\newtheorem{thm}{Theorem}

\newtheorem{prop}[thm]{Proposition}
\newtheorem{cor}[thm]{Corollary}
\newtheorem{lemma}[thm]{Lemma}
\newtheorem*{rem}{Remark}
\newtheorem{ex}[thm]{Example}
\newcommand{\ZZ}{\mathbb Z}
\newcommand{\QQ}{\mathbb Q}
\newcommand{\FF}{\mathbb F}
\newcommand{\A}{\mathcal A}
\newcommand{\Deltat}{\widetilde\Delta}
\DeclareMathOperator{\ord}{ord}
\DeclareMathOperator{\im}{im}
\DeclareMathOperator{\Ext}{Ext}
\DeclareMathOperator{\Hom}{Hom}
\newcommand{\id}{\mathrm{id}}
\newcommand{\pyscript}[1]{\mbox{\textit{\detokenize{#1}}}}
\usepackage{hyperref}
\hypersetup{colorlinks=true,linkcolor=magenta,citecolor=blue,urlcolor=black,
 pdftitle={A stable twisted Alexander polynomial obstruction to sliceness},pdfauthor={Vitalijs Brejevs}}
\title[A stable twisted Alexander polynomial obstruction]{A stable twisted Alexander polynomial obstruction to sliceness}
\author{Vitalijs Brejevs}
\address{Riga, Latvia}
\email{brejka@gmail.com}
\date{28 December 2026}
\begin{document}
\begin{abstract}
We generalise the twisted Alexander polynomial obstruction of Kirk and Livingston to cyclic branched covers of arbitrary degree. As an application, we show that a prime knot with at most $14$ crossings is topologically slice if and only if it is ribbon or has trivial Alexander polynomial. This result extends to knots with at most $19$ crossings whose Alexander polynomial has a non-zero complex root of multiplicity at least three. Smoothly, we deduce the slice--ribbon conjecture for prime knots with at most $15$ crossings and non-trivial Alexander polynomial.
\end{abstract}
\maketitle
\vspace{-1.15\baselineskip}

\section{Introduction and main results}\label{sec:intro}

By a \emph{slice knot} we mean a knot $K\subset S^3$ which bounds a locally flat, properly embedded disc in $B^4$, unless we explicitly refer to smooth sliceness. We say that $K$ is \emph{ribbon} if it bounds a smooth slice disc on which the squared radial function is Morse with no local maxima in the interior.

Recall that the Alexander polynomial $\Delta_K(s)$ of a slice knot $K$ satisfies the Fox--Milnor condition~\cite{fm}
\[
       \Delta_K(s)\doteq f(s)f(s^{-1})
       \quad\text{for some } f(s)\in\ZZ[s^{\pm1}],
\]
where $\doteq$ denotes equality up to multiplication by a unit. Kirk and Livingston~\cite{kl} generalised the Fox--Milnor condition to certain twisted Alexander polynomials associated to prime power cyclic covers of the knot exterior. Subsequently, Herald, Kirk and Livingston~\cite{hkl} showed how to calculate these polynomials starting with a Wirtinger presentation of the knot group.

We show that cyclic covers of arbitrary degree provide a sliceness obstruction complementary to that of Kirk and Livingston (Theorem~\ref{thm:main}). We use it to rule out topological sliceness for $1000$ out of $1429$ knots in the census of Dunfield and Gong~\cite{dg} whose status they left open (Proposition~\ref{prop:dg}). This gives a classification of topologically slice prime knots with at most $14$ crossings, and with at most $19$ crossings if the Alexander polynomial has a non-zero complex root of multiplicity at least three. In addition, the smooth slice--ribbon conjecture for prime knots with at most $15$ crossings and non-trivial Alexander polynomial follows (Corollaries~\ref{cor:small}--\ref{cor:smooth15}).

\subsection{The obstruction of Kirk and Livingston}
Let $X_K$ denote the exterior of $K$, $X_N$ its $N$-fold cyclic cover and $\Sigma_N(K)$ the $N$-fold cyclic cover of $S^3$ branched over $K$. Fix a prime $p$ and write $E=\QQ(\zeta_p)$, where $\zeta_p$ is a primitive $p$-th root of unity. We say that $g(t)\in E[t^{\pm1}]$ is a \emph{norm} if
\[
       g(t)\doteq f(t)\overline{f(t)}
       \quad\text{for some } f(t)\in E[t^{\pm1}],
\]
where the involution is given by $t\mapsto t^{-1}$ and $\zeta_p\mapsto\zeta_p^{-1}$.

Given a non-trivial character
\[
       \chi\colon H_1(\Sigma_N(K);\ZZ)\longrightarrow\ZZ/p,
\]
denote its pullback to $\pi_1(X_N)$ also by $\chi$, and let $\epsilon_N\colon\pi_1(X_N)\to\ZZ$ take a loop to the linking number of its projection with $K$ divided by $N$. Denote by $\Delta_{X_N,\chi}(t)$ the twisted Alexander polynomial of $X_N$ associated to the representation
\[
        \gamma\longmapsto\zeta_p^{\chi(\gamma)}t^{\epsilon_N(\gamma)}
\]
as in Section~\ref{sec:proof}. We define the \emph{reduced twisted Alexander polynomial} of $(K,\chi)$ to be
\[
       \Deltat_K^\chi(t)\doteq\frac{\Delta_{X_N,\chi}(t)}{t-1}.
\]

Suppose now that $N$ is a prime power, so that $H=H_1(\Sigma_N(K);\ZZ)$ is finite and admits a non-singular linking form $\lambda\colon H\times H\to\QQ/\ZZ$. A subgroup $A\subset H$ is a \emph{metaboliser} for $\lambda$ if
\[
          A=A^\perp=\{x\in H\mid \lambda(x,y)=0\text{ for all }y\in A\}.
\]
Given a slice disc $D$ for $K$, let $\Sigma_N(D)$ be the $N$-fold cyclic cover of $B^4$ branched over $D$ and $\iota\colon\Sigma_N(K)\hookrightarrow\Sigma_N(D)$ the inclusion. Then
\[
      A=\ker\big(H_1(\Sigma_N(K);\ZZ)\xrightarrow{\iota_*} H_1(\Sigma_N(D);\ZZ)\big)
\]
is a metaboliser invariant under covering transformations. Kirk and Livingston~\cite[Section~6]{kl} showed that for a slice knot $K$ and an odd prime $p$, the reduced twisted Alexander polynomial $\Deltat_K^\chi(t)$ must factor as a norm over $\QQ(\zeta_p)$ for every non-trivial character $\chi$ vanishing on $A$ (see~\cite[Theorem~3.3]{dg}).

In~\cite{hkl} this obstruction was used to show that two algebraically slice knots with $11$ crossings and fourteen with $12$ crossings are not topologically slice. Using $3$-fold branched covers, Aceto et al.~\cite{ammmps} obstructed sliceness of the closed braids $(\sigma_1\sigma_2^{-1})^n$ for $n \in \{11,17,23\}$, whilst in~\cite{brejevs} we adapted their argument to three further alternating $3$-braid closures. Dunfield and Gong~\cite{dg} used this obstruction at scale to rule out topological sliceness of over two million prime knots with at most $19$ crossings.

\subsection{A stable obstruction}
Let $W$ be the exterior of a slice disc $D\subset B^4$ for $K$, and write $W_N$ and $W_\infty$ for its $N$-fold and infinite cyclic covers. To deduce the norm factorisation, Kirk and Livingston extend $\chi$ to a character on the $N$-fold cyclic branched cover $\Sigma_N(D)$ (and hence, by pullback along $W_N\hookrightarrow\Sigma_N(D)$, to $W_N$). Indeed, if $\chi$ vanishes on $A=\ker\iota_*$, it factors through $\im\iota_*\subset H_1(\Sigma_N(D);\ZZ)$ and therefore extends to $H_1(\Sigma_N(D);\ZZ)$ upon enlarging its range to $\ZZ/p^k$ for some $k$.\footnote{For odd $p$, a polynomial over $\QQ(\zeta_p)$ that factors as a norm over $\QQ(\zeta_{p^k})$ is already a norm over $\QQ(\zeta_p)$~\cite[Lemma~6.4]{kl}, whereas this fails for $p=2$~\cite[Section~3.11]{dg}.}

For arbitrary $N$ the group $H_1(\Sigma_N(K);\ZZ)$ need not be finite. The linking form is then defined only on the torsion subgroup, so vanishing on a metaboliser imposes no restriction on characters factoring through the torsion-free quotient. Instead of working with the branched cover $\Sigma_N(D)$, we work directly with the unbranched cyclic covers $W_N$ and $W_\infty$ of the disc exterior $W$. Rather than keeping the cover degree $N$ fixed and enlarging the range of $\chi$ to $\ZZ/p^k$, we keep the character order $p$ fixed and \emph{stabilise} by passing to a higher cover of degree $Np^a$; in particular, our argument applies equally to $p=2$.

Write $X_\infty$ for the infinite cyclic cover of $X_K$ and let
\[
        R=\FF_p[s^{\pm1}],\qquad \A_p(K)=H_1(X_\infty;\FF_p),
\]
where $s$ acts by the covering transformation corresponding to a meridian $\mu$ of $K$. The $R$-module $\A_p(K)$ is the \emph{Alexander module} of $K$ with coefficients in $\FF_p$. Since $X_K$ has the homology of a circle, $\A_p(K)$ is finite-dimensional over $\FF_p$~\cite[Assertion~5]{milnor}, and in particular is a finitely generated torsion $R$-module. For any finitely generated torsion $R$-module $U\cong\bigoplus_iR/(f_i)$ we write $\ord_R U\doteq\prod_i f_i$ for its \emph{order}; thus $\ord_R\A_p(K)\doteq\Delta_K(s)\bmod p$.

Since $H_0(\Sigma_N(K);\ZZ)\cong\ZZ$ is torsion-free, the universal coefficient theorem gives $H_1(\Sigma_N(K);\FF_p)\cong H_1(\Sigma_N(K);\ZZ)\otimes_\ZZ\FF_p$. Identifying $\ZZ/p$ with the additive group of $\FF_p$, we henceforth regard characters as $\FF_p$-linear functionals $\chi\colon H_1(\Sigma_N(K);\FF_p)\to\FF_p$ (evaluating $\zeta_p^a$ for $a\in\FF_p$ via this identification).

Consider the commutative diagram induced by covering projections and inclusions,
\[
\begin{tikzcd}[column sep=large,row sep=normal]
 & \A_p(K) \arrow[r, "i_*"] \arrow[d] \arrow[dl, "\pi_N"'] & H_1(W_\infty;\FF_p) \arrow[d] \\
 H_1(\Sigma_N(K);\FF_p) & H_1(X_N;\FF_p) \arrow[l] \arrow[r] & H_1(W_N;\FF_p),
\end{tikzcd}
\]
where $\pi_N\colon\A_p(K)\to H_1(\Sigma_N(K);\FF_p)$ is the epimorphism induced by $X_\infty\to X_N\hookrightarrow\Sigma_N(K)$. Pulling a character $\chi\colon H_1(\Sigma_N(K);\FF_p)\to\FF_p$ back along the bottom-left map gives a character $\chi_X\colon H_1(X_N;\FF_p)\to\FF_p$ (vanishing on the lifted meridian $\mu^N$). If $\chi_X$ extends along the bottom-right map to $H_1(W_N;\FF_p)$, then chasing the diagram shows that $\chi\circ\pi_N$ vanishes on $P=\ker i_*\subseteq\A_p(K)$. Conversely, we show that if $\chi\circ\pi_N$ vanishes on $P$, then the pullback of $\chi_X$ to $H_1(X_{Np^a};\FF_p)$ extends to $H_1(W_{Np^a};\FF_p)$ for some $a\geqslant0$ depending only on $D$ and $p$. Recall that $D$ is \emph{homotopy ribbon} if the inclusion $X_K\hookrightarrow W$ induces an epimorphism on fundamental groups.

\begin{thm}\label{thm:main}
Let $D\subset B^4$ be a slice disc for $K$ with exterior $W$. For each prime $p$, let
\[
     P=\ker\big(\A_p(K)\longrightarrow H_1(W_\infty;\FF_p)\big).
\]
Then the following hold.
\begin{enumerate}
\item Writing $h(s)=\ord_R(\A_p(K)/P)$, we have $\ord_R P\doteq h(s^{-1})$. In particular, $\Delta_K(s)\doteq h(s)h(s^{-1})$ over $\FF_p$.
\item There exists an integer $a\geqslant0$ such that for every $N\geqslant1$ and every non-trivial character $\chi\colon H_1(\Sigma_N(K);\FF_p)\to\FF_p$ vanishing on $\pi_N(P)$, the reduced twisted Alexander polynomial $\Deltat_K^{\chi'}(t)$ of the pullback $\chi'$ of $\chi$ to $H_1(\Sigma_{Np^a}(K);\FF_p)$ is a norm over $\QQ(\zeta_p)$.
\end{enumerate}
If $D$ is homotopy ribbon, one may take $a=0$.
\end{thm}

In Section~\ref{sec:proof} we prove Theorem~\ref{thm:main} more generally for discs in integral homology $4$-balls with boundary $S^3$. Part~(1) is the $\FF_p$-coefficient analogue of the classical Fox--Milnor duality for the slice-disc kernel (cf.~\cite[Section~5]{kl}); we include it alongside part~(2) because both follow from the same duality lemma and constrain the same submodule $P$.

Because the exponent $a$ in Theorem~\ref{thm:main}(2) depends on the unknown slice disc $D$, it is not immediately clear how to apply the theorem without computing on arbitrarily large covers. However, we never need to compute on $X_{Np^a}$: in Section~\ref{subsec:pullback} we show that passing from $\chi$ to $\chi'$ simply raises every non-zero root of $\Deltat_K^\chi(t)$ to the $p^a$-th power. Calling a polynomial a \emph{stable norm} at $p$ if it becomes a norm after raising its roots to some $p$-power, we show in Section~\ref{sec:use} how to calculate $\Deltat_K^\chi(t)$ from a Wirtinger presentation and decide in finitely many steps whether it is a stable norm, using an explicit upper bound on $a$ depending only on $\Deltat_K^\chi$ (Proposition~\ref{prop:decide}).

\begin{rem}
The obstructions of Kirk--Livingston and Theorem~\ref{thm:main} are genuinely complementary. Theorem~\ref{thm:main} applies to arbitrary (in particular composite) covering degrees $N$ even when $H_1(\Sigma_N(K);\ZZ)$ is infinite, and handles $p=2$ directly. For instance, in Example~\ref{ex:15} the Alexander polynomial is $(s^2-s+1)^2$, whose roots modulo $7$ have order $6$; thus Kirk and Livingston's obstruction with $p=7$ cannot be applied to any prime-power cover, whereas Theorem~\ref{thm:main} at $(N,p)=(6,7)$ obstructs sliceness. Likewise, in Section~\ref{sec:census} we also apply Theorem~\ref{thm:main} with $p=2$. Note that tensor products of prime-power representations~\cite[Theorem~5.3]{fv} also yield composite-dimensional obstructions, whilst for homotopy ribbon discs arbitrary covering degrees already appear in~\cite[Theorem~5.4]{fv}; neither yields Theorem~\ref{thm:main} for general slice discs at composite degrees.

Conversely, when $N$ is a prime power and $p$ is odd, Kirk and Livingston's obstruction can be stronger: it requires $\Deltat_K^\chi(t)$ itself to be a norm (without passing to a higher cover) and restricts the kernel $A$ to be isotropic for the linking form. By contrast, passing to a higher cover in Theorem~\ref{thm:main}(2) can turn a non-norm into a norm. For $p$ odd, consider
\[
      f(t)=\frac{t^p-1}{t-1}=\prod_{i=1}^{p-1}(t-\zeta_p^i).
\]
Each factor is fixed up to units by the involution and occurs once, so $f$ is not a norm; however, raising its roots to the $p$-th power yields $(t-1)^{p-1}$, which is a norm. In Example~\ref{ex:collision} we give a knot for which, at $(N,p)=(6,7)$, none of the sixteen reduced polynomials is a norm, whilst two agree with $f(t)$ up to units and therefore become norms on the $(6\cdot7)$-fold cover. Thus that calculation obstructs a homotopy ribbon disc ($a=0$) without obstructing sliceness.
\end{rem}

\subsection{Knots in the Dunfield--Gong census}\label{subsec:census-intro}
We use version~1 of the census of Dunfield and Gong~\cite{data} and count knots up to mirror image. Following~\cite[Section~1.8]{dg}, we call a knot \emph{plausibly slice} if its signature vanishes and its Alexander polynomial satisfies the Fox--Milnor condition. Write $\mathcal{PS}_{19}$ for the set of plausibly slice prime knots with at most $19$ crossings. Let $\mathcal U_{\mathrm{top}}$ and $\mathcal U_{\mathrm{sm}}$ be the subsets of $\mathcal{PS}_{19}$ for which Dunfield and Gong left topological and smooth sliceness open, respectively.

Table~8 in~\cite{dg} identifies $24$ knots in $\mathcal U_{\mathrm{top}}\cap\mathcal U_{\mathrm{sm}}$ none of which bounds a homotopy ribbon disc. Thus a smoothly slice knot amongst the $24$ would have provided a counterexample to the slice--ribbon conjecture. In Section~\ref{sec:census} we prove the following.

\begin{prop}\label{prop:dg}
Of the $1429$ knots in $\mathcal U_{\mathrm{top}}$, at least $1000$ are not topologically slice, including all $24$ potential counterexamples to the slice--ribbon conjecture and all knots with at most $15$ crossings except possibly $K15n77799$ and $K15n115646$.
\end{prop}

In particular, this settles the two outstanding cases with $14$ crossings, $K14n3713$ and $K14n4621$, and gives the following classification.

\begin{cor}\label{cor:small}
A prime knot with at most $14$ crossings is topologically slice if and only if it is ribbon or has trivial Alexander polynomial.
\end{cor}

By keeping track of the multiplicities of the factors of $\Delta_K$ in Theorem~\ref{thm:main}(1) (Lemma~\ref{cor:subspace}), we obtain the following result for the full range of the census.

\begin{cor}\label{cor:multiple}
Let $K$ be a prime knot with at most $19$ crossings. If $\Delta_K$ has a non-zero complex root of multiplicity at least three, then $K$ is topologically slice if and only if it is ribbon.
\end{cor}

The two $15$-crossing knots left undecided by Proposition~\ref{prop:dg} were already known not to be smoothly slice~\cite[Tables~1 and~2]{dg}. This gives the following result in the smooth category.

\begin{cor}\label{cor:smooth15}
Let $K$ be a prime knot with at most $15$ crossings and non-trivial Alexander polynomial. Then $K$ is smoothly slice if and only if it is ribbon.
\end{cor}

Since the census was compiled, $121$ knots in $\mathcal U_{\mathrm{top}}\cap\mathcal U_{\mathrm{sm}}$ have been shown not to be smoothly slice, three by Sano~\cite{sano} and the remaining $118$ by Grlj~\cite{grlj}. Of the $804$ knots in Proposition~\ref{prop:dg} which belong to $\mathcal U_{\mathrm{sm}}$, $120$ appear on their lists. Thus we obstruct smooth sliceness of a further $684$ knots, including all $24$ mentioned above (see Section~\ref{sec:comparison}).

\smallskip
\noindent\textbf{Code and data.} The list of knots in Proposition~\ref{prop:dg}, together with the code and data used in our calculations, are available at:\newline\url{https://github.com/vbrej/stable-tap-obstruction}.

\section{Cyclic covers and twisted Alexander polynomials}\label{sec:proof}

In this section we prove Theorem~\ref{thm:main}, in the greater generality of a locally flat, properly embedded disc $D$ in an integral homology $4$-ball with boundary $S^3$. Put $K=\partial D$. The exterior $W$ of $D$ has boundary the $3$-manifold $M_K$ obtained by zero-framed surgery on $K$, and the inclusion of a meridian into $W$ is an integral homology equivalence~\cite[Proposition~15.3]{fnop}.

After fixing our conventions for cyclic covers and twisted homology, we will follow~\cite[Section~6]{kl} to identify $\Deltat_K^\chi(t)$ with the order of the twisted first homology of a cyclic cover of $M_K$. A twisted duality lemma for compact $4$-manifolds (Lemma~\ref{lem:image}) will then yield part~(1) of Theorem~\ref{thm:main}, and combining it with a character-extension result (Lemma~\ref{lem:extend}) will establish part~(2).

\subsection{Cyclic covers}\label{subsec:cyclic}
Fix a prime $p$ and a based meridian $\mu$ of $K$ and let $\epsilon\colon\pi_1(X_K)\to\ZZ$ be the abelianisation homomorphism taking $\mu$ to $1$. Write $\epsilon$ also for the induced homomorphism on $\pi_1(M_K)$ and, given a disc $D$ as above, for its extension to $\pi_1(W)$. For $Y=X_K,M_K$ or $W$, denote by $Y_N$ and $Y_\infty$ the $N$-fold and infinite cyclic covers of $Y$ determined by $\epsilon$, and put
\[
  \epsilon_N\colon\pi_1(Y_N)\longrightarrow\ZZ,\qquad
  \epsilon_N(\gamma)=\epsilon(\gamma)/N.
\]
We take $s$ to act on $Y_\infty$ by the covering transformation corresponding to $\mu$. Thus, fixing a lift of the basepoint and denoting by $[\gamma]$ the class in $H_1(Y_\infty;\FF_p)$ of the lift of a loop $\gamma\in\ker\epsilon$, we have
\[
                    [\mu\gamma\mu^{-1}]=s[\gamma].
\]
It follows that, on abelianising $\pi_1(Y_N)=\ker\epsilon\rtimes\langle\mu^N\rangle$ and taking coefficients in $\FF_p$ (noting that conjugation by $\mu^N$ acts as $s^N$ on $H_1(Y_\infty;\FF_p)$), we obtain
\[
 H_1(Y_N;\FF_p)\cong
 \frac{H_1(Y_\infty;\FF_p)}{(s^N-1)H_1(Y_\infty;\FF_p)}\oplus\FF_p,
\]
where the first summand is the image of $H_1(Y_\infty;\FF_p)$ under the covering projection and the second is generated by the lift of $\mu^N$.

Since the zero-framed longitude of $K$ bounds a Seifert surface in $X_K$, it lifts to a null-homologous loop in $X_\infty$; consequently, the inclusion $X_\infty\hookrightarrow M_\infty$ induces an isomorphism
\[
       \A_p(K)=H_1(X_\infty;\FF_p)\xrightarrow{\;\cong\;} H_1(M_\infty;\FF_p).
\]
On the other hand, filling $X_N$ to obtain $\Sigma_N(K)$ kills the lift of $\mu^N$. Thus, as in~\cite[Section~5.2]{fv},
\begin{align}
 H_1(X_N;\FF_p)\cong H_1(M_N;\FF_p)
     &\cong \A_p(K)/(s^N-1)\A_p(K)\oplus\FF_p,\nonumber\\
 H_1(\Sigma_N(K);\FF_p)&\cong \A_p(K)/(s^N-1)\A_p(K).\label{eq:branched}
\end{align}
Under the latter identification $\pi_N$ is the quotient map. Given a character $\chi\colon H_1(\Sigma_N(K);\FF_p)\to\FF_p$, setting $\chi(\mu^N)=0$ gives characters on $\pi_1(X_N)$ and $\pi_1(M_N)$ (corresponding to $\chi_X$ in Section~\ref{sec:intro}), both of which we also denote by $\chi$. Moreover, for any $d\geqslant1$, the branched covering projection $\Sigma_{Nd}(K)\to\Sigma_N(K)$ induces the canonical epimorphism
\[
       \A_p(K)/(s^{Nd}-1)\A_p(K)\longrightarrow\A_p(K)/(s^N-1)\A_p(K).
\]
Hence the pullback $\chi'$ of a non-trivial character $\chi$ to $H_1(\Sigma_{Nd}(K);\FF_p)$ is again non-trivial and satisfies $\chi'\pi_{Nd}=\chi\pi_N$.

\subsection{Twisted homology}\label{subsec:twisted}
Throughout this section we work with two Laurent polynomial rings with involution:
\[
       R=\FF_p[s^{\pm1}]\qquad\text{and}\qquad \Lambda=E[t^{\pm1}]=\QQ(\zeta_p)[t^{\pm1}],
\]
with involutions $\bar s=s^{-1}$ on $R$ and $\bar t=t^{-1}$, $\overline{\zeta_p}=\zeta_p^{-1}$ on $\Lambda$. For $\mathcal R\in\{R,\Lambda\}$, we write $\ord_{\mathcal R}$ for the order of a finitely generated torsion $\mathcal R$-module, defined as for $R$ in Section~\ref{sec:intro}.

Following~\cite[Section~2]{kl} and~\cite[Section~2]{hkl}, we take $\pi=\pi_1(Y)$ to act on the left on the chains of the universal cover $\widetilde Y$ of $Y$ and, given a right $\ZZ[\pi]$-module $V$, write
\[
       C_*(Y;V)=V\otimes_{\ZZ[\pi]}C_*(\widetilde Y).
\]
The compact manifolds we consider have the homotopy type of finite CW complexes~\cite[Theorem~3.16]{fnop}.

For $Y=X_K,M_K$ or $W$, give $R$ the right action of $\pi_1(Y)$ defined by $f(s)\cdot\gamma=f(s)s^{\epsilon(\gamma)}$, so that $H_i(Y;R)\cong H_i(Y_\infty;\FF_p)$. When $Y=X_K$ or $W$, the manifold $Y$ has the homology of a circle, so $H_*(Y;R)$ is finite-dimensional over $\FF_p$ by Milnor~\cite[Assertion~5]{milnor}, and in particular $R$-torsion.

For $Y=X_K$ or $W$ and a character $\psi\colon H_1(Y_N;\FF_p)\to\FF_p$, write $\Lambda_\psi$ for $\Lambda$ with the right action of $\pi_1(Y_N)$ given by
\[
           f(t)\cdot\gamma=f(t)\zeta_p^{\psi(\gamma)}t^{\epsilon_N(\gamma)}.
\]
Since $Y$ has the homology of a circle and $\zeta_p^\psi$ has $p$-group image, applying Friedl and Powell~\cite[Proposition~4.1]{fp} to $\mu\hookrightarrow Y$ and $\ZZ\to\ZZ/N$ shows that $H_*(Y_N;\Lambda_\psi)$ is $\Lambda$-torsion.

Each of the actions above is given by a homomorphism $\rho\colon\pi_1(Y)\to\mathcal R^\times$ satisfying $\overline{\rho(\gamma)}=\rho(\gamma)^{-1}$ for $\mathcal R\in\{R,\Lambda\}$; write $\mathcal R_\rho$ for $\mathcal R$ equipped with this right $\pi_1(Y)$-action (for instance, $\Lambda_\psi$ above corresponds to $\rho(\gamma)=\zeta_p^{\psi(\gamma)}t^{\epsilon_N(\gamma)}$). For any compact oriented $n$-manifold $Y$ such that $H_*(Y;\mathcal R_\rho)$ is $\mathcal R$-torsion, Poincar\'e--Lefschetz duality with twisted coefficients~\cite[Theorem~A.15]{fnop} and the universal coefficient theorem give $H_n(Y,\partial Y;\mathcal R_\rho)=0$ and, for $0\leqslant j<n$,
\begin{equation}\label{eq:duality}
 H_j(Y,\partial Y;\mathcal R_\rho)\cong
 \overline{\Ext^1_{\mathcal R}(H_{n-j-1}(Y;\mathcal R_\rho),\mathcal R)},
\end{equation}
where the bar denotes change of scalars by the involution and the $\Hom$ term vanishes as in~\cite[(2.6)]{kl}.

\subsection{The reduced twisted Alexander polynomial}\label{subsec:reduced}
Let $K$ be any knot (not necessarily slice) and $\chi\colon H_1(\Sigma_N(K);\FF_p)\to\FF_p$ a non-trivial character. Recall from~\cite[Definitions~2.1 and~8.5]{hkl} that
\[
 \Delta_{X_N,\chi}(t)\doteq\ord_\Lambda H_1(X_N;\Lambda_\chi),\qquad
 \Deltat_K^\chi(t)\doteq\frac{\Delta_{X_N,\chi}(t)}{t-1}.
\]
Giving $\Lambda$ the corresponding action of $\pi_1(M_N)$, we claim that
\begin{equation}\label{eq:reduced}
        \Deltat_K^\chi(t)\doteq\ord_\Lambda H_1(M_N;\Lambda_\chi)
\end{equation}
and $\Deltat_K^\chi(t)\doteq\overline{\Deltat_K^\chi(t)}$. Indeed, since $\chi(\mu^N)=0$, the character $\chi$ is non-trivial on $\ker\epsilon_N$, so $H_0(X_N;\Lambda_\chi)=H_0(M_N;\Lambda_\chi)=0$ by~\cite[Proposition~3.2(3)]{fv}. The zero-surgery filling attaches a solid torus $D^2\times S^1$ to $X_N$ whose core represents $\mu^N$ and hence acts by $t$; by excision, the relative chain complex of $(M_N,X_N)$ is $\Lambda\xrightarrow{\,t-1\,}\Lambda$ in degrees $3$ and $2$, so $H_2(M_N,X_N;\Lambda_\chi)\cong\Lambda/(t-1)$ is the sole non-zero relative homology group. Since $H_*(X_N;\Lambda_\chi)$ is torsion, so is $H_*(M_N;\Lambda_\chi)$. As $M_N$ is closed with $H_0(M_N;\Lambda_\chi)=0$, \eqref{eq:duality} gives $H_2(M_N;\Lambda_\chi)=0$. The exact sequence of the pair $(M_N,X_N)$ therefore reduces to
\[
 0\longrightarrow\Lambda/(t-1)\longrightarrow H_1(X_N;\Lambda_\chi)
   \longrightarrow H_1(M_N;\Lambda_\chi)\longrightarrow0,
\]
and taking orders gives~\eqref{eq:reduced}. Applying~\eqref{eq:duality} in degree one gives
\[
  H_1(M_N;\Lambda_\chi)\cong\overline{\Ext^1_\Lambda(H_1(M_N;\Lambda_\chi),\Lambda)},
\]
whence $\Deltat_K^\chi(t)\doteq\overline{\Deltat_K^\chi(t)}$, as $\Ext^1_\Lambda(\Lambda/(f),\Lambda)\cong\Lambda/(f)$ implies $\Ext^1_\Lambda(L,\Lambda)\cong L$ for any finitely generated torsion $\Lambda$-module $L$.

\subsection{The kernel of the map induced by inclusion}
We will use the following lemma twice, first with $\mathcal R=R$ to determine the order of the submodule $P$ of $\A_p(K)$ and subsequently with $\mathcal R=\Lambda$ to show that a reduced twisted Alexander polynomial is a norm.

\begin{lemma}\label{lem:image}
Let $U$ be a compact oriented $4$-manifold with boundary $V$ and let $i\colon V\hookrightarrow U$ denote inclusion. Let $\mathcal R\in\{R,\Lambda\}$, and let $\mathcal R_\rho$ be $\mathcal R$ with the right $\pi_1(U)$-action (restricted to $\pi_1(V)$) determined by a homomorphism
\[
   \rho\colon\pi_1(U)\longrightarrow\mathcal R^\times,\qquad
   \overline{\rho(\gamma)}=\rho(\gamma)^{-1}
   \quad(\gamma\in\pi_1(U)).
\]
Suppose that $H_*(U;\mathcal R_\rho)$ is torsion and $i$ induces an isomorphism
\[
       i_*\colon H_0(V;\mathcal R_\rho)\longrightarrow H_0(U;\mathcal R_\rho).
\]
Then $H_1(V;\mathcal R_\rho)$ is torsion, and the map $i_*\colon H_1(V;\mathcal R_\rho)\to H_1(U;\mathcal R_\rho)$ satisfies
\[
        \ord_{\mathcal R}\ker i_*\doteq\overline{\ord_{\mathcal R}\im i_*}.
\]
In particular, $\ord_{\mathcal R} H_1(V;\mathcal R_\rho)$ is a norm.
\end{lemma}
\begin{proof}
We suppress the coefficient module $\mathcal R_\rho$. By~\eqref{eq:duality}, $H_*(U,V)$ is torsion and hence so is $H_*(V)$ by the long exact sequence of the pair. In particular,
\[
 H_3(U,V)\cong\overline{\Ext^1_{\mathcal R}(H_0(U),\mathcal R)},\qquad
 H_2(V)\cong\overline{\Ext^1_{\mathcal R}(H_0(V),\mathcal R)}.
\]
By naturality of the universal coefficient theorem and the formula for the boundary of a cap product~\cite[Lemma~A.13]{fnop}, the boundary map $H_3(U,V)\to H_2(V)$ corresponds, up to sign, to the map on $\Ext^1$ induced by $i_*\colon H_0(V)\to H_0(U)$ and is therefore an isomorphism. The long exact sequence of the pair now gives
\begin{align*}
 0&\longrightarrow H_2(U)\longrightarrow H_2(U,V)\longrightarrow\ker i_*\longrightarrow0,\\
 0&\longrightarrow\im i_*\longrightarrow H_1(U)\longrightarrow H_1(U,V)\longrightarrow0.
\end{align*}
Taking orders and using $\ord H_j(U,V)\doteq\overline{\ord H_{3-j}(U)}$ for $j=1,2$ yields
\begin{align*}
 (\ord H_2(U))(\ord\ker i_*)&\doteq\overline{\ord H_1(U)},\\
 (\ord\im i_*)(\overline{\ord H_2(U)})&\doteq\ord H_1(U).
\end{align*}
Applying the involution to the second relation gives
\[
 (\overline{\ord\im i_*})(\ord H_2(U))\doteq\overline{\ord H_1(U)},
\]
and cancelling the non-zero factor $\ord H_2(U)$ yields $\ord\ker i_*\doteq\overline{\ord\im i_*}$. By multiplicativity of orders, $\ord H_1(V)\doteq(\ord\im i_*)\overline{(\ord\im i_*)}$, which is a norm.
\end{proof}

\begin{proof}[Proof of Theorem~\ref{thm:main}, part~(1)]
Let $D$ be as in the statement of the theorem and consider the inclusion $M_K\hookrightarrow W$ with coefficients in $\mathcal R=R$. By Section~\ref{subsec:twisted}, $H_*(W;R)$ is torsion and, since $\epsilon$ is onto for both spaces, the inclusion induces an isomorphism on $H_0$, both groups being isomorphic to $R/(s-1)$. Under the identification $H_1(M_\infty;\FF_p)\cong\A_p(K)$ of Section~\ref{subsec:cyclic}, the induced map on first homology is
\[
       i_*\colon\A_p(K)\longrightarrow H_1(W_\infty;\FF_p).
\]
As $\ker i_*=P$ and $\im i_*\cong\A_p(K)/P$, applying Lemma~\ref{lem:image} with $\mathcal R=R$ gives
\[
 \ord_R P\doteq\overline{\ord_R(\A_p(K)/P)}\doteq h(s^{-1}),
\]
where $h(s)=\ord_R(\A_p(K)/P)$. Thus $\Delta_K(s)\doteq h(s)h(s^{-1})$ over $\FF_p$ by multiplicativity of orders.
\end{proof}

\subsection{Extending characters}
To complete the proof of Theorem~\ref{thm:main}, we show how to extend a character vanishing on $\pi_N(P)$ from $M_N$ over $W_N$, possibly after passing to a higher cover $W_{Np^a}$. Fix $N\geqslant1$ and write $B=H_1(W_\infty;\FF_p)$ and $I=\im i_*\subset B$, where $i_*$ is as in the proof of part~(1). Under the identifications of Section~\ref{subsec:cyclic}, the map on first homology induced by $M_N\hookrightarrow W_N$ is given by
\[
  \frac{\A_p(K)}{(s^N-1)\A_p(K)}\oplus\FF_p
       \longrightarrow\frac{B}{(s^N-1)B}\oplus\FF_p,\qquad
       (x,c)\longmapsto(i_*(x),c),
\]
where we have written representatives for the elements of the quotients.

Let $\chi\colon H_1(\Sigma_N(K);\FF_p)\to\FF_p$ vanish on $\pi_N(P)$. Since $\ker i_*=P$, we have a well-defined $\FF_p$-linear map
\[
        \ell\colon I\longrightarrow\FF_p,\qquad i_*(x)\longmapsto\chi(\pi_N(x)).
\]
It follows that $\chi$ extends over $W_N$ if and only if $\ell$ factors through the image of $I$ in $B/(s^N-1)B$. Whilst $\ell$ vanishes on $(s^N-1)I$ by definition of $\pi_N$, for such a factorisation we need it to vanish on the possibly larger subspace $I\cap(s^N-1)B$.

\begin{lemma}\label{lem:extend}
Let $d=p^a\geqslant\dim_{\FF_p} B$. If $\chi$ vanishes on $\pi_N(P)$, then the pullback of $\chi$ under the covering projection $M_{Nd}\to M_N$ extends to a character on $H_1(W_{Nd};\FF_p)$.
\end{lemma}
\begin{proof}
Since the pullback of $\chi$ to $M_{Nd}$ induces the same map $\ell$ on $I$, it suffices to show that
\[
                     I\cap(s^{Nd}-1)B\subseteq(s^N-1)I.
\]
Indeed, $\ell$ then descends to the image of $I$ in $B/(s^{Nd}-1)B$, so that we may extend it by linearity to this quotient and set the character equal to zero on the lift of $\mu^{Nd}$.

Let $T$ denote multiplication by $s^N-1$ on $B$. Since the descending chain $B\supseteq TB\supseteq T^2B\supseteq\cdots$ stabilises in at most $\dim_{\FF_p}B$ steps, the bound $d\geqslant\dim_{\FF_p}B$ implies $T^dB=T^{d+1}B$. Thus $T$ restricts to an automorphism of $T^dB$ and hence also of its invariant subspace $I\cap T^dB$. As $s^{Nd}-1=(s^N-1)^d$ in characteristic $p$, we obtain
\[
          I\cap(s^{Nd}-1)B=I\cap T^dB=T(I\cap T^dB)\subseteq TI,
\]
as required.
\end{proof}

\begin{proof}[Proof of Theorem~\ref{thm:main}, part~(2)]
Since $B$ is finite-dimensional by Section~\ref{subsec:twisted}, we may fix an integer $a\geqslant0$ with $d=p^a\geqslant\dim_{\FF_p}B$ independently of $N$ and $\chi$. Given a non-trivial character $\chi$ as above, let $\chi'$ be its pullback to $M_{Nd}$ and, by Lemma~\ref{lem:extend}, choose an extension $\psi$ of $\chi'$ to $H_1(W_{Nd};\FF_p)$.

Consider the coefficient module $\Lambda_\psi$ over $\Lambda$ defined in Section~\ref{subsec:twisted} (with covering degree $Nd$). By Section~\ref{subsec:twisted} the homology $H_*(W_{Nd};\Lambda_\psi)$ is torsion, and since $\chi'$ is non-trivial on $\ker\epsilon_{Nd}$ in $\pi_1(M_{Nd})$, we have $H_0(M_{Nd};\Lambda_{\chi'})=H_0(W_{Nd};\Lambda_\psi)=0$ by~\cite[Proposition~3.2(3)]{fv}. Applying Lemma~\ref{lem:image} with $\mathcal R=\Lambda$ to $(W_{Nd},M_{Nd})$ and using~\eqref{eq:reduced}, we conclude that
\[
 \Deltat_K^{\chi'}(t)\doteq\ord_\Lambda H_1(M_{Nd};\Lambda_{\chi'})
\]
is a norm.

Finally, if $D$ is homotopy ribbon, the epimorphism $\pi_1(X_K)\to\pi_1(W)$ restricts to an epimorphism on the kernels of $\epsilon$. Thus $I=B$ and $\ell$ vanishes on $(s^N-1)B$, so that $\chi$ extends over $W_N$ and we may take $a=0$.
\end{proof}

\section{Obstructing sliceness}\label{sec:use}

Theorem~\ref{thm:main}(2) guarantees a norm factorisation on a cover of degree $Np^a$, where $a$ depends on the unknown slice disc $D$. To turn this into a practical sliceness obstruction at degree $N$, we proceed in four steps:
\begin{enumerate}
\item express $\Deltat_K^{\chi'}$ algebraically in terms of $\Deltat_K^\chi$ to eliminate the unknown exponent $a$ (Section~\ref{subsec:pullback});
\item identify collections of characters guaranteed to contain ones vanishing on $\pi_N(P)$ (Section~\ref{subsec:choose});
\item compute the corresponding reduced twisted Alexander polynomials from a Wirtinger presentation (Sections~\ref{subsec:representations} and~\ref{subsec:fox});
\item decide in finitely many steps whether a given polynomial is a stable norm (Section~\ref{subsec:stable}).
\end{enumerate}
All of these steps and intermediate results are illustrated by worked examples in Section~\ref{subsec:examples}.

\subsection{Pulling back characters and stable norms}\label{subsec:pullback}
For a non-zero Laurent polynomial $f(t)\in E[t^{\pm1}]$ with non-zero roots $\alpha_1,\ldots,\alpha_r$ counted with multiplicity in an algebraic closure of $E$, we define
\[
     T_j f(t)=\prod_{i=1}^r(t-\alpha_i^j),\qquad j\geqslant1.
\]
Since any Galois automorphism over $E$ permutes the $\alpha_i$ and hence also the $\alpha_i^j$, the polynomial $T_j f$ has coefficients in $E$. We say that $f$ is a \emph{stable norm} at $p$ if $T_{p^a}f$ is a norm over $E$ for some $a\geqslant0$.

\begin{lemma}\label{lem:pullback}
Let $K$ be any knot, $N,d\geqslant1$, and $\chi\colon H_1(\Sigma_N(K);\FF_p)\to\FF_p$ a non-trivial character. Let $\chi'$ be the pullback of $\chi$ to $H_1(\Sigma_{Nd}(K);\FF_p)$. Then
\[
              \Deltat_K^{\chi'}(u)\doteq (T_d\Deltat_K^\chi)(u).
\]
\end{lemma}
\begin{proof}
Write $E_\chi$ for $E$ with the right action of $\pi_1(M_N)$ given by $\gamma\mapsto\zeta_p^{\chi(\gamma)}$ and put $\Lambda'=E[u^{\pm1}]$. By Kirk and Livingston~\cite[Theorem~2.1]{kl},
\[
 H_1(M_N;\Lambda_\chi)\cong H_1(M_\infty;E_\chi)
       \cong H_1(M_{Nd};\Lambda'_{\chi'})
\]
as $E$-vector spaces. Since $\chi(\mu^N)=0$, the variables $t$ and $u$ act on $H_1(M_\infty;E_\chi)$ as the covering transformations corresponding to $\mu^N$ and $\mu^{Nd}$, respectively, so $u$ acts by $t^d$. If $M$ represents the invertible linear map $t$ on this finite-dimensional vector space, then by~\eqref{eq:reduced}
\[
 \Deltat_K^\chi(t)\doteq\det(t\,\id-M),\qquad
 \Deltat_K^{\chi'}(u)\doteq\det(u\,\id-M^d).
\]
If the eigenvalues of $M$ are $\alpha_1,\ldots,\alpha_r$ counted with multiplicity, then those of $M^d$ are $\alpha_1^d,\ldots,\alpha_r^d$, which proves the lemma.
\end{proof}

Combining Theorem~\ref{thm:main}(2) with Lemma~\ref{lem:pullback} shows that if $K$ is slice, then for every $N\geqslant1$ and every non-trivial character $\chi\colon H_1(\Sigma_N(K);\FF_p)\to\FF_p$ vanishing on $\pi_N(P)$, the polynomial $\Deltat_K^\chi(t)$ is a stable norm at $p$.

\subsection{Choosing the characters}\label{subsec:choose}
For any $N\geqslant1$, consider the dual character space
\[
 V_N=\Hom_{\FF_p}\big(H_1(\Sigma_N(K);\FF_p),\FF_p\big),
 \qquad S\chi=\chi\circ s,
\]
where $s$ acts on $H_1(\Sigma_N(K);\FF_p)$ by the covering transformation induced from $X_\infty$, and $S$ is its transpose. If $K$ bounds a slice disc $D$ (in an integral homology $4$-ball as in Section~\ref{sec:proof}), with associated submodule $P\subseteq\A_p(K)$ as in Theorem~\ref{thm:main}, then $D$ determines the $S$-invariant subspace
\[
 C_N=\{\chi\in V_N\mid \chi(\pi_N(P))=0\}\subseteq V_N,
\]
and as noted above, $\Deltat_K^\chi(t)$ is a stable norm at $p$ for every non-zero $\chi\in C_N$. Since $D$ and its kernel $P$ are unknown, we cannot compute $C_N$ directly. Instead, we use Theorem~\ref{thm:main}(1) to constrain which $S$-invariant subspaces of $V_N$ can occur, and obstruct sliceness by showing that every allowed candidate contains a non-zero character whose reduced polynomial is not a stable norm. We do this at two levels: Lemma~\ref{cor:line} locates a single simple $S$-invariant subspace inside $C_N$, whilst Lemma~\ref{cor:subspace} uses the full factorisation of $\Delta_K$ (with multiplicities) to prescribe the characteristic polynomial of $S$ on the whole of $C_N$.

In the first approach, we start from a monic irreducible factor $q(s)$ of $\Delta_K(s)$ over $\FF_p$ with $q(0)\ne0$, and choose the covering degree $N$ to be the multiplicative order of $s$ in the field $R/(q)$. Write $\bar q(s)=q(s^{-1})$. Since $q$ divides $s^N-1$, we have
\[
 \A_p(K)/q\A_p(K)\cong H_1(\Sigma_N(K);\FF_p)/qH_1(\Sigma_N(K);\FF_p),
\]
and similarly for $\bar q$.

\begin{lemma}\label{cor:line}
With $q$ and $N$ as above, if $K$ bounds a slice disc $D$, then for some $q'\in\{q,\bar q\}$ there exists an $R$-module epimorphism
\[
       v\colon H_1(\Sigma_N(K);\FF_p)\longrightarrow R/(q')
\]
such that every character vanishing on $\ker v$ lies in $C_N$ (and in particular, $\Deltat_K^\chi(t)$ is a stable norm at $p$ for every non-trivial such character).
\end{lemma}
\begin{proof}
Let $P$ be the submodule associated to $D$ in Theorem~\ref{thm:main}. By part~(1) of the theorem, either $q$ or $\bar q$ divides the order of $\A_p(K)/P$, so that for some $q'\in\{q,\bar q\}$ we may map a cyclic summand of $\A_p(K)/P$ onto $R/(q')$. Since $s^N-1$ annihilates $R/(q')$, the resulting epimorphism from $\A_p(K)$ factors through $\pi_N$, giving the required map $v$. As $\pi_N(P)\subseteq\ker v$, every character vanishing on $\ker v$ lies in $C_N$, and the final assertion follows from Theorem~\ref{thm:main}(2) and Lemma~\ref{lem:pullback}.
\end{proof}

The characters vanishing on $\ker v$ form a simple $S$-invariant subspace of $C_N$ of dimension $\deg q'$. To obstruct sliceness via Lemma~\ref{cor:line}, we therefore seek, for each possible kernel $\ker v$, one non-trivial character vanishing on it for which the reduced polynomial is not a stable norm. If $q\doteq\bar q$ and $\A_p(K)/q\A_p(K)$ is one-dimensional over $R/(q)$, there is only one kernel to consider (see Example~\ref{ex:15}).

Lemma~\ref{cor:line} only tests individual simple $S$-invariant subspaces of $V_N$: it cannot obstruct sliceness if every simple $S$-invariant subspace consists solely of stable norms, even when combining them into a larger $S$-invariant subspace produces characters that are not stable norms. Using the full factorisation $\Delta_K(s)\doteq h(s)h(s^{-1})$ in Theorem~\ref{thm:main}(1) restricts the entire subspace $C_N$ by prescribing the characteristic polynomial of $S$ on $C_N$. To make degrees and candidate sets concrete, we represent each non-zero element of $R=\FF_p[s^{\pm1}]$ by its unique canonical representative in $\FF_p[s]$ which is monic with non-zero constant term.

Fix a prime $p$ and a covering degree $N\geqslant1$. For each monic polynomial $h\in\FF_p[s]$ with $h(0)\ne0$ and $\Delta_K(s)\doteq h(s)h(s^{-1})$ over $\FF_p$, let $h_N$ be the product of all monic irreducible factors of $h$ dividing $s^N-1$, counted with their multiplicities in $h$, and let $\mathcal H_N$ be the set of all polynomials $h_N$ arising in this way.

\begin{lemma}\label{cor:subspace}
Suppose that $h_N$ divides $s^N-1$ for every $h_N\in\mathcal H_N$. If $K$ bounds a slice disc $D$, then the characteristic polynomial of $S$ on $C_N$ belongs to $\mathcal H_N$ (and $\Deltat_K^\chi(t)$ is a stable norm at $p$ for every non-zero $\chi\in C_N$).
\end{lemma}
\begin{proof}
Let $P$ be the submodule associated to $D$ in Theorem~\ref{thm:main} and put $I=\A_p(K)/P$. Taking $h=\ord_R I\in\FF_p[s]$ to be its canonical monic representative, Theorem~\ref{thm:main}(1) implies that the associated polynomial $h_N$ lies in $\mathcal H_N$, and hence divides $s^N-1$ by hypothesis.

Under the identification~\eqref{eq:branched}, the map $\pi_N\colon\A_p(K)\to H_1(\Sigma_N(K);\FF_p)$ is the quotient by $(s^N-1)\A_p(K)$, so
\[
 H_1(\Sigma_N(K);\FF_p)/\pi_N(P)
 \cong\A_p(K)/\big(P+(s^N-1)\A_p(K)\big)
 \cong I/(s^N-1)I.
\]
Since $C_N=\{\chi\in V_N\mid \chi(\pi_N(P))=0\}$ consists precisely of the $\FF_p$-linear functionals on $H_1(\Sigma_N(K);\FF_p)$ factoring through this quotient, $C_N$ is identified with the $\FF_p$-dual of $I/(s^N-1)I$.

Since $R$ is a principal ideal domain, $I$ decomposes into its primary summands $I=\bigoplus_q I_q$ over the monic irreducible factors $q$ of $h$. If $q\nmid s^N-1$, then $\gcd(q,s^N-1)=1$, so multiplication by $s^N-1$ is an automorphism of $I_q$ and this summand vanishes in the quotient. If $q\mid s^N-1$, then $\ord_R I_q$ divides $h_N$ and hence divides $s^N-1$; since the order of a torsion $R$-module annihilates it, multiplication by $s^N-1$ vanishes on $I_q$, so $I_q$ survives intact in $I/(s^N-1)I$. Thus $I/(s^N-1)I$ has order $h_N$.

For any finitely generated torsion $R$-module, the characteristic polynomial of multiplication by $s$ coincides with its order (as seen on cyclic summands $R/(f)$). Passing to the $\FF_p$-dual replaces $s$ by its transpose $S$ without changing the characteristic polynomial. Therefore $S$ has characteristic polynomial $h_N$ on $C_N$, and in particular $\dim_{\FF_p}C_N=\deg h_N$. The final assertion follows from Theorem~\ref{thm:main}(2) and Lemma~\ref{lem:pullback}.
\end{proof}

To obstruct sliceness via Lemma~\ref{cor:subspace}, we enumerate all $S$-invariant subspaces of $V_N$ whose characteristic polynomial lies in $\mathcal H_N$ and find in each one a non-zero character $\chi$ for which $\Deltat_K^\chi(t)$ is not a stable norm at $p$. To test the hypothesis and compute $h_N$ directly: $h_N\mid s^N-1$ if and only if $g=\gcd(h,s^N-1)$ satisfies $\gcd(h/g,s^N-1)=1$, in which case $h_N=g$; when $h$ has an irreducible factor of multiplicity greater than one, this requires choosing $N$ divisible by $p$ so that $s^N-1$ has repeated factors over $\FF_p$. By the Cayley--Hamilton theorem, any candidate subspace for a given $h_N\in\mathcal H_N$ is annihilated by $h_N(S)$ and therefore lies in $\ker h_N(S)$. Since every finite-dimensional $S$-invariant subspace is generated by the $S$-orbits of its elements, we enumerate all candidates by forming sums of spans of $S$-orbits inside $\ker h_N(S)$ of dimension at most $\deg h_N$ and retaining those with characteristic polynomial $h_N$ (see Example~\ref{ex:spaces}).

\subsection{Representations of the knot group}\label{subsec:representations}
Following~\cite[Sections~5--7]{hkl} and~\cite[Section~4]{brejevs}, we compute the characters of Lemmas~\ref{cor:line} and~\ref{cor:subspace} and their associated knot-group representations from a Wirtinger presentation of $\pi_1(X_K)$ with meridional generators $g_0=\mu,g_1,\ldots,g_{k-1}$.

Let $L$ be an auxiliary $R$-module on which $s$ acts by $r$, where $r^N=\id$. Given an $R$-module homomorphism $v\colon H_1(\Sigma_N(K);\FF_p)\to L$, put
\[
                 v_g=v\big(\pi_N([g\mu^{-1}])\big)
\]
for each generator $g$. Then $v_\mu=0$, and since $[hx\mu^{-2}]=[h\mu^{-1}]+s[x\mu^{-1}]$ (and similarly for $yh$), a Wirtinger relation $hx=yh$ imposes the linear equation
\begin{equation}\label{eq:colour}
                 (\id-r)v_h+rv_x-v_y=0.
\end{equation}
Conversely, as in~\cite[Section~5.1]{hkl}, any solution of~\eqref{eq:colour} with $v_\mu=0$ defines a homomorphism
\[
  \pi_1(X_K)\longrightarrow\ZZ\ltimes L,\qquad g\longmapsto(s,r^{-1}v_g),
\]
where $\ZZ\ltimes L$ carries the product
\[
  (s^i,a)(s^j,b)=(s^{i+j},r^{-j}a+b).
\]
Restricting to $\ker\epsilon$ and abelianising over $\FF_p$ yields a unique $R$-module homomorphism $v\colon H_1(\Sigma_N(K);\FF_p)\to L$. Composing $v$ with an $\FF_p$-linear functional $\ell\colon L\to\FF_p$ then produces a character
\[
  \chi=\ell\circ v\colon H_1(\Sigma_N(K);\FF_p)\longrightarrow\FF_p.
\]
Note that multiplying $\chi$ by $c\in\FF_p^\times$ applies the Galois automorphism $\zeta_p\mapsto\zeta_p^c$ of $E$ to $\Deltat_K^\chi(t)$, whilst replacing $\chi$ by $S\chi$ applies a covering transformation; both operations preserve norms and commute with $T_p$, so the stable norm condition is constant on each orbit under $\FF_p^\times$ and $S$.

We first apply this setup to Lemma~\ref{cor:line}. Take $L=R/(q')$, where $q'\in\{q,\bar q\}$ is as in Lemma~\ref{cor:line}, and identify $r$ with the image of $s$ in $L$. Since $q'$ is irreducible, $L$ is a field and hence simple as an $R$-module; thus every non-zero solution of~\eqref{eq:colour} with $v_\mu=0$ gives an epimorphism $v$, and two such epimorphisms have the same kernel if and only if they differ by multiplication by an element of $L^\times$. If the solution space has dimension $u$ over $L$, there are $(|L|^u-1)/(|L|-1)$ distinct kernels of $v$. For a fixed epimorphism $v$, non-singularity of the trace pairing on the finite extension $L/\FF_p$ implies that the non-trivial characters vanishing on $\ker v$ are precisely
\[
  \chi(x)=\operatorname{Tr}_{L/\FF_p}(c\,v(x)),\qquad c\in L^\times.
\]
Scaling $c$ by $\FF_p^\times$ scales $\chi$ by $\FF_p^\times$, whilst replacing $c$ by $rc$ replaces $\chi$ by $S\chi$; it therefore suffices to test one representative $c$ for each coset in $L^\times/(\FF_p^\times\langle r\rangle)$.

To adapt the same calculation to Lemma~\ref{cor:subspace} and recover the full character space $V_N$ together with $S$, we simply change the auxiliary module to $L=\FF_p^N$, letting $r$ be the cyclic shift
\[
          (a_0,\ldots,a_{N-1})\longmapsto(a_1,\ldots,a_{N-1},a_0)
\]
and $\ell\colon L\to\FF_p$ projection onto the first coordinate. The map $v\mapsto\ell\circ v$ is an isomorphism from the solution space of~\eqref{eq:colour} with $v_\mu=0$ to $V_N$, with inverse
\[
        \chi\longmapsto v_\chi,\qquad
        v_\chi(x)=\big(\chi(x),\chi(sx),\ldots,\chi(s^{N-1}x)\big).
\]
Since $v_\chi(sx)=r v_\chi(x)=v_{S\chi}(x)$, the operator $S$ acts on solutions by cyclically shifting each $v_g$ one place to the left, uniformly even when $p$ divides $N$ and $S$ is not diagonalisable.

Now let $\chi=\ell\circ v$ be any non-trivial character obtained by either construction, and let $X$ be the $N\times N$ matrix
\[
  X=\begin{pmatrix}
    0 & 1 & 0 & \cdots & 0 \\
    0 & 0 & 1 & \cdots & 0 \\
    \vdots & \vdots & \ddots & \ddots & \vdots \\
    0 & 0 & \cdots & 0 & 1 \\
    t & 0 & \cdots & 0 & 0
  \end{pmatrix}.
\]
Writing $\Lambda=E[t^{\pm1}]$ as in Section~\ref{sec:proof} and following~\cite[Section~7]{hkl}, inducing $\Lambda_\chi$ from $\pi_1(X_N)$ to $\pi_1(X_K)$ in the ordered $\Lambda$-basis $1\otimes\mu^j$, $0\leqslant j<N$ (with $1\otimes\mu^N=t\otimes1$), produces the representation $\varphi_\chi\colon\pi_1(X_K)\to\mathrm{GL}(N,\Lambda)$ acting on row vectors by\footnote{The diagonal factor appears to the left of $X$ because of our choice of $g\mu^{-1}$ in the definition of $v_g$; when $L=\FF_p^N$ with $r$ the cyclic shift and $\ell$ the first coordinate, $\ell(r^jv_g)$ is simply the $j$-th entry of $v_g$.}
\begin{equation}\label{eq:monomial}
     \varphi_\chi(g)=\operatorname{diag}\big(\zeta_p^{\ell(r^jv_g)}\big)_{j=0}^{N-1}X.
\end{equation}
By Shapiro's lemma, as in~\cite[Theorem~7.1]{hkl}, we have an isomorphism of $\Lambda$-modules
\[
       H_1(X_N;\Lambda_\chi)\cong H_1(X_K;\Lambda^N_{\varphi_\chi}).
\]

\subsection{Calculating twisted Alexander polynomials}\label{subsec:fox}
Let $r_0,\ldots,r_{k-1}$ denote the relators in the above Wirtinger presentation and let $\Psi=(\partial r_i/\partial g_j)_{i,j=0}^{k-1}$ be its Fox matrix. The row corresponding to $hxh^{-1}y^{-1}$ has $1-y$, $h$ and $-1$ in the columns corresponding to $h$, $x$ and $y$, respectively, and zeroes elsewhere. Write $\Phi_\chi$ for the matrix obtained by dropping a redundant row and the column corresponding to $\mu$ from $\Psi$ and applying the natural extension of $\varphi_\chi$ to the group ring entrywise. Then, as in~\cite[Section~9]{hkl},
\begin{equation}\label{eq:fox}
    \Deltat_K^\chi(t)\doteq
       \frac{\det\Phi_\chi}{(t-1)\det(\varphi_\chi(\mu)-\id)}
       \doteq\frac{\det\Phi_\chi}{(t-1)^2}.
\end{equation}

\subsection{Factoring as a stable norm}\label{subsec:stable}
Suppose that $0\ne f\in E[t^{\pm1}]$ satisfies $f\doteq\bar f$, as is the case for $\Deltat_K^\chi(t)$, and call an irreducible factor $h$ of $f$ \emph{self-dual} if $h\doteq\bar h$. Since the remaining irreducible factors occur in pairs $h,\bar h$ with the same multiplicity, $f$ is a norm if and only if every self-dual irreducible factor occurs with even multiplicity.

Observe that $T_j$ is multiplicative and $T_j\bar h\doteq\overline{T_jh}$, so that $T_j$ takes norms to norms. Thus in determining whether $f$ is a stable norm we may first discard all pairs of factors $h,\bar h$, including pairs of associated self-dual factors, in which case either no factors remain and $f$ is a norm, or we are left with the square-free product $g$ of the distinct self-dual irreducible factors occurring with odd multiplicity. Normalise $g$ to a polynomial in $E[t]$ with $g(0)\ne0$, put $b=\deg g>0$, and let $j$ be the largest positive integer satisfying $p^{j-1}\leqslant b^2$.

We say that two distinct roots $\alpha,\beta$ of $g$ \emph{collide} under $p$-powering if $\alpha^{p^i}=\beta^{p^i}$ for some $i\geqslant1$, i.e.\ their ratio $\alpha/\beta$ is a $p$-power root of unity. For $g$ to become a norm under $T_{p^a}$, odd multiplicities must merge into even ones, which requires collisions among the roots of $g$, either within a single factor (as in Section~\ref{sec:intro}) or across distinct factors. Because the degree of the field generated by any two roots of $g$ is bounded by $b^2$, no new collisions can occur past $T_{p^j}g$.

\begin{prop}\label{prop:decide}
With $f$, $g$, $b$ and $j$ as above, $f$ is a stable norm if and only if $T_{p^j}g$ is a norm. In particular, if $p$ is odd and $g$ has an odd number of irreducible factors, then $f$ is not a stable norm.
\end{prop}
\begin{proof}
By the above it suffices to consider $g$, and since $T_pT_{p^i}=T_{p^{i+1}}$, if $T_{p^i}g$ is a norm then so is $T_{p^k}g$ for all $k\geqslant i$. We will show that after $j$ applications of $T_p$ the multiplicities of the self-dual factors no longer change.

Suppose that two distinct roots $\alpha$ and $\beta$ of $g$ collide, and choose $i\geqslant1$ minimal with $\alpha^{p^i}=\beta^{p^i}$. Then $\alpha/\beta$ is a primitive $p^i$-th root of unity, so that
\[
          p^{i-1}=[E(\zeta_{p^i}):E]\leqslant [E(\alpha,\beta):E]\leqslant b^2.
\]
Hence $i\leqslant j$, meaning that all collisions between roots of $g$ have already occurred in $T_{p^j}g$. It follows that for $k\geqslant j$ raising to the $p$-th power gives a multiplicity-preserving bijection between the distinct roots of $T_{p^k}g$ and those of $T_{p^{k+1}}g$. Since this bijection commutes both with the Galois action over $E$ and with $\alpha\mapsto\bar\alpha^{-1}$, the self-dual irreducible factors of the two polynomials correspond with the same multiplicities, proving the first assertion.

For the second assertion, let $\alpha$ be a root of a self-dual irreducible polynomial $h$ and observe that $T_ph$ is a power of the minimal polynomial of $\alpha^p$ over $E$, which is again self-dual. The exponent is $[E(\alpha):E(\alpha^p)]$, which is either $1$ or $p$ since $\zeta_p\in E$. Thus for $p$ odd the number of self-dual irreducible factors counted with multiplicity remains odd under iteration, even if distinct factors give rise to the same irreducible factor.
\end{proof}

In practice, the parity criterion in the second assertion often rules out a stable norm immediately, without applying $T_p$ at all (as in Example~\ref{ex:15} below).

\subsection{Worked examples}\label{subsec:examples}
We now present four examples illustrating the methods of Sections~\ref{subsec:pullback}--\ref{subsec:stable}, using knot names and planar diagram codes from the Dunfield--Gong census~\cite{data}. The knots in Examples~\ref{ex:15}--\ref{ex:fullprop} ($K15n157903$, $19nh_{045662243}$, $19nh_{045662245}$, $19nh_{082006127}$ and $19nh_{115271018}$) all belong to $\mathcal U_{\mathrm{top}}\cap\mathcal U_{\mathrm{sm}}$, meaning that both their topological and smooth sliceness were left open in~\cite{dg}. The final knot $17nh_{0038156}$ in Example~\ref{ex:collision} is already known not to be topologically slice and serves as a negative example illustrating root collisions. Throughout, write $\Phi_j$ for the $j$-th cyclotomic polynomial.

First, we illustrate the simple-quotient obstruction of Lemma~\ref{cor:line} together with the parity criterion of Proposition~\ref{prop:decide}.

\begin{ex}\label{ex:15}
Let $K=K15n157903$, which has Alexander polynomial
\[
               \Delta_K(s)=(s^2-s+1)^2=\Phi_6(s)^2.
\]
Taking $p=7$, we have $\Phi_6(s)=(s-3)(s-5)$ over $\FF_7$, and both roots $3$ and $5$ have multiplicative order $N=6$ in $\FF_7^\times$. Lemma~\ref{cor:line} therefore prescribes the covering degree $N=6$ and leads us to consider $R$-module epimorphisms $v\colon H_1(\Sigma_6(K);\FF_7)\to R/(q')\cong\FF_7$ for $q'\in\{s-3,s-5\}$, i.e.\ with $s$ acting on $\FF_7$ by multiplication by $3$ or $5$. Note that by~\eqref{eq:branched}, $H_1(\Sigma_m(K);\FF_7)\cong\A_7(K)/(s^m-1)\A_7(K)$ vanishes unless $\Delta_K$ and $s^m-1$ share a root over $\FF_7$; hence a cyclic branched cover of $K$ admits a non-trivial character of order $7$ only if its degree $m$ is divisible by $6$, so no prime-power cover yields a Kirk--Livingston obstruction at $p=7$.

To obtain a Wirtinger presentation of the knot group, we number the crossings from $0$ in the order in which they occur in the planar diagram code and write $g_i$ for the meridian of the arc leaving the $i$-th undercrossing. The relations $g_hg_x=g_yg_h$ are given by the triples $(h,x,y)$:
\[
\begin{array}{ccccc}
 (13,3,0)&(9,13,1)&(1,9,2)&(12,1,3)&(3,12,4)\\
 (10,5,0)&(5,6,10)&(4,5,7)&(7,4,8)&(6,9,7)\\
 (9,10,8)&(2,11,14)&(11,12,2)&(4,13,11)&(8,6,14).
\end{array}
\]
For each of $r=3,5$ in $L=\FF_7$, the space of solutions of~\eqref{eq:colour} with $v_{g_0}=0$ is one-dimensional over $\FF_7$, so each $q'\in\{s-3,s-5\}$ yields a single kernel of $v$. Since $L=\FF_7$, the coset space $L^\times/(\FF_7^\times\langle r\rangle)$ is trivial and we take $\ell=\id$. Normalising $v_{g_1}=1$, dropping the first row and column of the Fox matrix, applying~\eqref{eq:monomial} to obtain an $84\times84$ matrix $\Phi_\chi$, and computing $\Deltat_K^\chi(t)$ via~\eqref{eq:fox}, we obtain (up to units):
\[
\begin{array}{ccl}
 r &(v_{g_0},\ldots,v_{g_{14}})&\Deltat_K^\chi(t)\\[2pt]\hline
 5 &\mathtt{013115005014131}&(t-1)^2(t^2-\tfrac{71}{49}t+1)\\[4pt]
 3 &\mathtt{015113003016151}&(t-1)^2(t^2-\tfrac{127}{49}t+1).
\end{array}
\]
Factoring over $\QQ(\zeta_7)$ in SageMath (as in \pyscript{period_audit.py}), both quadratics are irreducible; each is self-dual since it is reciprocal with rational coefficients. In either polynomial the quadratic occurs once whilst $t-1$ occurs twice, so neither polynomial is a stable norm by the parity criterion of Proposition~\ref{prop:decide}. It follows from Lemma~\ref{cor:line} that $K15n157903$ is not topologically slice.
\end{ex}

Next, we illustrate how the invariant-subspace test of Lemma~\ref{cor:subspace} succeeds where testing individual simple quotients via Lemma~\ref{cor:line} fails.

\begin{ex}\label{ex:spaces}
Let $K=19nh_{045662243}$ or $19nh_{045662245}$ and take $(N,p)=(6,5)$. Over $\FF_5$ we have
\[
        \Delta_K(s)\doteq(s+1)^2(s+2)(s+3)\Phi_6(s)^2.
\]
Here $s+1$ and $\Phi_6(s)=s^2-s+1$ are irreducible and self-reciprocal, whilst $s+2$ and $s+3$ are reciprocal to each other up to units (since $2\cdot3\equiv1\pmod5$). The canonical monic factors $h\in\FF_5[s]$ satisfying $\Delta_K(s)\doteq h(s)h(s^{-1})$ are therefore $h=(s+1)\Phi_6(s)(s+i)$ for $i=2,3$. Neither $s+2$ nor $s+3$ divides $s^6-1$, as their roots have multiplicative order $4$ in $\FF_5^\times$, whereas both $s+1$ and $\Phi_6(s)$ divide $s^6-1$. Hence $g=\gcd(h,s^6-1)=(s+1)\Phi_6(s)=s^3+1$ satisfies $\gcd(h/g,s^6-1)=1$ in both cases, giving $h_6=s^3+1\mid s^6-1$ and $\mathcal H_6=\{s^3+1\}$. By Lemma~\ref{cor:subspace}, for any slice disc $D$ the associated subspace $C_6\subseteq V_6$ has characteristic polynomial $s^3+1$ (and hence dimension $3$), with every non-zero character in $C_6$ yielding a stable norm.

Numbering the $19$ meridians as in Example~\ref{ex:15} and solving~\eqref{eq:colour} over $L=\FF_5^6$ with $v_{g_0}=0$, row reduction yields a $3$-dimensional character space $V_6$, with $S$ acting by cyclically shifting each $v_{g_i}$ one place to the left. Since $\dim_{\FF_5} V_6=3=\deg h_6$, any slice disc forces $C_6=V_6$, so \emph{every} non-zero character in $V_6$ must give a stable norm.

Because $h_6(S)=(S+\id)\Phi_6(S)=0$ on $V_6$ and the factors $s+1$ and $\Phi_6(s)$ are coprime, $V_6$ splits into two $S$-invariant primary summands
\[
        V_6=U_1\oplus U_2,\qquad
        U_1=\ker(S+\id),\quad U_2=\ker\Phi_6(S),
\]
of dimensions $1$ and $2$, respectively; these consist of the characters factoring through the simple quotients $R/(s+1)$ and $R/(\Phi_6)$. Thus every non-zero character in $V_6$ writes uniquely as $\chi=\chi_1+\chi_2$ with $\chi_1\in U_1$ and $\chi_2\in U_2$. Grouping the $5^3-1=124$ non-zero characters into lines over $\FF_5$ gives $124/4=31$ lines, and it suffices to test one representative per $S$-orbit of lines. Since $S^3=-\id$ fixes every line, each orbit has size $1$ or $3$; a line is fixed by $S$ precisely when it is an eigenspace over $\FF_5$, so the unique fixed line is $U_1$, and the remaining $30$ lines form $10$ orbits of size $3$ (two in $U_2$ and eight mixed).

For each of the eleven $S$-orbit representatives, we drop the first row and column of the Fox matrix, apply~\eqref{eq:monomial} to obtain a $108\times108$ matrix $\Phi_\chi$, compute $\Deltat_K^\chi(t)$ via~\eqref{eq:fox} and test for a stable norm over $\QQ(\zeta_5)$ using Proposition~\ref{prop:decide} (implemented in \pyscript{period_spaces.py}). For both knots we obtain:
\[
\begin{array}{lrrrc}
\text{Type of }\chi=\chi_1+\chi_2 & \text{Characters} & \text{Lines} & \text{$S$-orbits} & \text{Stable norm?}\\[2pt]\hline
\chi_1\ne0,\ \chi_2=0 & 4 & 1 & 1 & \text{yes}\\
\chi_1=0,\ \chi_2\ne0 & 24 & 6 & 2 & \text{yes}\\
\chi_1\ne0,\ \chi_2\ne0 & 96 & 24 & 8 & \text{no}
\end{array}
\]
Every character supported on a single summand (and thus every character accessible to Lemma~\ref{cor:line}) gives a stable norm, whereas none of the $96$ mixed characters does so. Since $C_6=V_6$, it follows from Lemma~\ref{cor:subspace} that neither knot is topologically slice.
\end{ex}

When $p$ is odd and $g$ has an even number of irreducible factors, or when $p=2$ (so the parity criterion does not apply), we must invoke the full threshold test $T_{p^j}g$ of Proposition~\ref{prop:decide}. Both situations occur in the census of Section~\ref{sec:census}.

\begin{ex}\label{ex:fullprop}
Let $K=19nh_{082006127}$, which has $\Delta_K(s)=\Phi_6(s)^2$, and take $(N,p)=(6,5)$. Over $\FF_5$ the polynomial $\Phi_6$ is irreducible and self-reciprocal, so $L=R/(\Phi_6)\cong\FF_{25}$ and the solution space of~\eqref{eq:colour} with $v_{g_0}=0$ is one-dimensional over $L$, giving a single kernel in Lemma~\ref{cor:line}. Since $|\FF_5^\times|=4$, $|\langle r\rangle|=6$ and $\FF_5^\times\cap\langle r\rangle=\{\pm1\}$, there are $|L^\times/(\FF_5^\times\langle r\rangle)|=24/12=2$ coset representatives to test.

Computing the reduced twisted Alexander polynomials from the $108\times108$ matrices $\Phi_\chi$ via~\eqref{eq:fox}, one coset yields a norm over $\QQ(\zeta_5)$, whilst the other yields
\[
  \Deltat_K^\chi(t)\doteq (t-1)^2\,h_1(t)\,h_2(t),
\]
where
\begin{align*}
  h_1(t)&=t^2+\tfrac{1}{5}(-\zeta_5^3+\zeta_5^2-\zeta_5+1)t-\zeta_5^3,\\
  h_2(t)&=t^2+\tfrac{1}{5}(2\zeta_5^3+\zeta_5+2)t-\zeta_5^2
\end{align*}
are two distinct irreducible self-dual quadratics over $\QQ(\zeta_5)$. Because $g=h_1h_2$ has two irreducible factors, the parity criterion of Proposition~\ref{prop:decide} is inconclusive. Applying the full criterion, we have $b=\deg g=4$ and $b^2=16$, so the largest positive integer $j$ satisfying $5^{j-1}\leqslant16$ is $j=2$ ($p^j=25$). Computing $T_{25}g$ again produces two distinct irreducible self-dual quadratics over $\QQ(\zeta_5)$; hence $T_{25}g$ is not a norm, $\Deltat_K^\chi(t)$ is not a stable norm, and $19nh_{082006127}$ is not topologically slice.

Similarly, when $p=2$ the odd-prime parity criterion never applies, so the three exclusions at $(N,p)=(6,2)$ in Section~\ref{sec:census} rely throughout on the full test $T_{2^j}g$ over $\QQ$. For instance, for $19nh_{115271018}$ one obstructing character yields the self-dual irreducible quartic $g(t)=t^4+\tfrac{412}{291}t^3+\tfrac{1010}{291}t^2+\tfrac{412}{291}t+1$ ($b=4$, $b^2=16$, $j=5$), for which $T_{32}g$ remains irreducible over $\QQ$ and is therefore not a norm. Both calculations are verified by \pyscript{check_examples.py}.
\end{ex}

We conclude this section with a negative example showing that Theorem~\ref{thm:main} can obstruct a homotopy ribbon disc ($a=0$) without obstructing sliceness. In contrast with Dunfield and Gong's homotopy ribbon obstruction~\cite[Theorem~3.12]{dg} (which arises at prime-power covering degrees and $p=2$ from the failure of odd-prime norm descent), the phenomenon here arises at a composite covering degree and an odd prime from root collisions under $T_p$.

\begin{ex}\label{ex:collision}
Let $K=17nh_{0038156}$ and take $(N,p)=(6,7)$. Since $\Phi_6(s)=(s-3)(s-5)$ over $\FF_7$, solving~\eqref{eq:colour} for $r=3,5$ with $v_{g_0}=0$ gives, up to scalar multiplication, sixteen non-zero solutions. As $L=\FF_7$ in either case, the characters associated to any one solution differ by a non-zero scalar and hence give Galois conjugate polynomials. Taking $\ell=\id$, we find that for fourteen of the sixteen kernels in Lemma~\ref{cor:line} the reduced twisted Alexander polynomial is not a stable norm. For each of the remaining two we obtain $\det\Phi_\chi\doteq(t-1)(t^7-1)$, whence by~\eqref{eq:fox}
\[
  \Deltat_K^\chi(t)\doteq\frac{(t-1)(t^7-1)}{(t-1)^2}
                 =\frac{t^7-1}{t-1}=\Phi_7(t).
\]
The script \pyscript{check_collision.py} calculates these two solutions and their determinants from the diagram in~\cite{data}. As observed in Section~\ref{sec:intro}, $\Phi_7(t)$ is not a norm over $\QQ(\zeta_7)$ even though $T_7\Phi_7=(t-1)^6$ is a norm. Thus this calculation rules out a homotopy ribbon disc ($a=0$) without obstructing general sliceness of $K$.
\end{ex}

\section{Knots in the Dunfield--Gong census}\label{sec:census}

Recall the notation $\mathcal{PS}_{19}$, $\mathcal U_{\mathrm{top}}$ and $\mathcal U_{\mathrm{sm}}$ from Section~\ref{subsec:census-intro}. We use the knot names and planar diagram codes in~\cite{data}. The following table gives the counts by crossing bound~\cite[Theorem~1.9 and Tables~1 and~2]{dg}.
\begin{center}
\renewcommand{\arraystretch}{1.1}
\begin{tabular}{llrrr}
&&\multicolumn{3}{c}{At most $n$ crossings}\\
Question left open&Set&$n=14$&$n=15$&$n=19$\\\hline
Topological sliceness&$\mathcal U_{\mathrm{top}}$&2&11&1429\\
Smooth sliceness&$\mathcal U_{\mathrm{sm}}$&16&55&11383\\
Both&$\mathcal U_{\mathrm{top}}\cap\mathcal U_{\mathrm{sm}}$&2&7&1133
\end{tabular}
\end{center}

\subsection{Proof of Proposition~\ref{prop:dg}}
Our exclusion of $1000$ knots from $\mathcal U_{\mathrm{top}}$ proceeds in three stages: we first apply the simple-quotient test of Lemma~\ref{cor:line} to rule out $920$ knots, then use ribbon concordances from~\cite{dg} to propagate nonsliceness to a further $59$ knots, and finally apply the invariant-subspace test of Lemma~\ref{cor:subspace} to eliminate $21$ more.

\begin{proof}[Proof of Proposition~\ref{prop:dg}]
Throughout, for a knot $K\in\mathcal U_{\mathrm{top}}$, an integer $N\geqslant2$ and a prime $p$, we evaluate reduced twisted Alexander polynomials $\Deltat_K^\chi(t)$ from the Wirtinger presentation of~\cite{data} via~\eqref{eq:fox} and test whether they are stable norms at $p$ using Proposition~\ref{prop:decide}.

\smallskip
\noindent\textit{Step~1: Simple quotients.}
To apply Lemma~\ref{cor:line}, we choose a monic irreducible factor $q$ of $\Delta_K$ over $\FF_p$ whose roots have multiplicative order $N$, so that $q\mid\Phi_N$. For each $q'\in\{q,\bar q\}$ we solve~\eqref{eq:colour} over $L=R/(q')$ with $v_{g_0}=0$, representing each of the $(|L|^u-1)/(|L|-1)$ kernels of $v$ by the vector whose first non-zero coordinate is~$1$. Using the trace pairing of Section~\ref{subsec:representations}, we test one representative $c$ for each coset in $L^\times/(\FF_p^\times\langle r\rangle)$, stopping for a given kernel as soon as one character fails to yield a stable norm.

Table~\ref{tab:witness} summarises the exclusions obtained in this way across five pairs $(N,p)$.

\begin{table}[ht]
\centering
\renewcommand{\arraystretch}{1.1}
\begin{tabular}{cccrr}
$N$&$p$&Degrees of factors of $\Phi_N$ over $\FF_p$&Knots&Kernels of $v$\\\hline
6&5&2&892&8,092\\
6&7&1, 1&18&106\\
6&13&1, 1&1&28\\
10&3&4&3&84\\
12&5&2, 2&6&62\\\hline
&&&920&8,372
\end{tabular}
\caption{Exclusions by Lemma~\ref{cor:line}. Each knot and its kernels are counted under the first pair that excludes it.}\label{tab:witness}
\end{table}

The script \pyscript{period_corollary.py} finds an obstructing character for each of the $8372$ kernels, excluding $920$ knots in $\mathcal U_{\mathrm{top}}$ (see Example~\ref{ex:15} for a knot counted in the second row). The first row counts all $24$ potential counterexamples to the slice--ribbon conjecture from~\cite[Table~8]{dg} as well as both $14$-crossing knots, $K14n3713$ and $K14n4621$.

\smallskip
\noindent\textit{Step~2: Ribbon concordances.}
Dunfield and Gong~\cite[Section~7 and Table~12]{dg} found ribbon concordances (up to mirror image) from $112$ other knots in $\mathcal U_{\mathrm{top}}$ to either $K14n3713$ or $K14n4621$. Since concordance preserves topological sliceness and neither target is topologically slice by Step~1, none of these $112$ knots is topologically slice. As $53$ of them were already excluded in Step~1, this yields $59$ further exclusions and leaves $450$ knots in $\mathcal U_{\mathrm{top}}$.

\smallskip
\noindent\textit{Step~3: Invariant character subspaces.}
For $21$ of the remaining $450$ knots we apply Lemma~\ref{cor:subspace}. Given $(N,p)$, we list all monic factors $h\in\FF_p[s]$ with $h(0)\ne0$ and $\Delta_K(s)\doteq h(s)h(s^{-1})$ over $\FF_p$, verify that $g=\gcd(h,s^N-1)$ satisfies $\gcd(h/g,s^N-1)=1$ (confirming $h_N=g\mid s^N-1$), compute $V_N$ and $S$ via~\eqref{eq:colour} over $L=\FF_p^N$ (Section~\ref{subsec:representations}) and enumerate all candidate subspaces in $\ker h_N(S)$ as described in Section~\ref{subsec:choose}.

\begin{table}[!ht]
\centering
\renewcommand{\arraystretch}{1.1}
\begin{tabular}{cccrrr}
$N$&$p$&$h_N$&$\deg h_N$&Knots&Subspaces\\\hline
6&5&$(s+1)\Phi_6$&3&2&2\\
10&3&$(s+1)\Phi_{10}$&5&2&164\\
26&3&$(s+1)q'$&4&4&8\\[2pt]
6&2&$\Phi_6^2$&4&3&63\\
18&3&$\Phi_6^2$&4&2&242\\
30&5&$\Phi_6^2$&4&8&8\\\hline
&&&&21&487
\end{tabular}
\caption{Further exclusions by Lemma~\ref{cor:subspace}. The last column counts the candidate subspaces for $C_N$, summed over the knots in each row. For $N=26$, $q'$ is either of the two monic cubic factors common to $\Delta_K$ and $\Phi_{26}$ over $\FF_3$.}\label{tab:spaces}
\end{table}

Table~\ref{tab:spaces} falls into two regimes. In the first three rows, $h_N$ is a product of two distinct irreducible factors, so $C_N$ splits into two primary summands and contains mixed characters with non-zero components in both; these mixed characters provide the obstruction when each summand alone is inconclusive (see Example~\ref{ex:spaces}). In the last three rows, $\Delta_K\doteq\Phi_6^4$ over $\FF_p$, forcing $h=\Phi_6^2$. To ensure that $\Phi_6^2$ divides $s^N-1$, we take the least $N$ with this property: writing $N=mp^a$ with $p\nmid m$, we have $s^N-1=(s^m-1)^{p^a}$ over $\FF_p$ with $s^m-1$ square-free. For instance, over $\FF_3$ we have $\Phi_6(s)=(s+1)^2$, so $\Phi_6^2=(s+1)^4$ divides $(s^2-1)^{3^a}$ precisely when $3^a\geqslant4$, giving $N=2\cdot3^2=18$.

The script \pyscript{period_spaces.py} finds in each of the $487$ candidate subspaces a non-zero character whose reduced polynomial is not a stable norm, ruling out all $21$ knots by Lemma~\ref{cor:subspace}.

\smallskip
\noindent\textit{Summary.}
Combining Steps~1--3 gives $920+59+21=1000$ exclusions in $\mathcal U_{\mathrm{top}}$. Of the eleven knots in $\mathcal U_{\mathrm{top}}$ with at most $15$ crossings, eight are counted in the first row of Table~\ref{tab:witness} and one ($K15n157903$, Example~\ref{ex:15}) in the second, leaving only $K15n77799$ and $K15n115646$.
\end{proof}

\subsection{Proofs of the corollaries}

\begin{proof}[Proof of Corollary~\ref{cor:small}]
By Proposition~\ref{prop:dg} neither of the two knots in $\mathcal U_{\mathrm{top}}$ with at most $14$ crossings is topologically slice. Every prime knot in this range recorded as topologically slice in~\cite{data} either has trivial Alexander polynomial or is known to be ribbon~\cite{ghmr,dg}. Conversely, every ribbon knot is slice and every knot with trivial Alexander polynomial is topologically slice by Freedman's theorem~\cite[Theorem~11.7B]{fq}.
\end{proof}

Moreover, the disc produced by~\cite[Theorem~11.7B]{fq} has infinite cyclic complement group and is therefore homotopy ribbon; thus every topologically slice prime knot with at most $14$ crossings is topologically homotopy ribbon.

\begin{proof}[Proof of Corollary~\ref{cor:multiple}]
Choose the representative of $\Delta_K$ in $\ZZ[s]$ with non-zero constant term and positive leading coefficient. Then $\Delta_K$ has a non-zero complex root of multiplicity at least three if and only if
\[
                \deg\gcd(\Delta_K,\Delta_K',\Delta_K'')>0
                \quad\text{over }\QQ.
\]
Applying this test to $\mathcal{PS}_{19}$ with \pyscript{check_multiple.py} gives $61664$ knots. Dunfield and Gong~\cite{data} found ribbon discs for $35886$ of these and obstructed topological sliceness for $25687$.

Of the remaining $91$ knots, $90$ have Alexander polynomial $\Phi_6^4$ and one has Alexander polynomial $\Phi_6^6$. In the proof of Proposition~\ref{prop:dg} we excluded $19$ of these knots by Lemma~\ref{cor:line} and $59$ by ribbon concordance. The last three rows of Table~\ref{tab:spaces} account for the remaining thirteen. This leaves only the ribbon knots, all of which are topologically slice.
\end{proof}

\begin{proof}[Proof of Corollary~\ref{cor:smooth15}]
Of the $9110$ knots in $\mathcal{PS}_{19}$ with at most $15$ crossings and non-trivial Alexander polynomial, Dunfield and Gong~\cite{data} found ribbon discs for $6196$ and obstructed smooth sliceness of all but seven of the remainder. All seven lie in $\mathcal U_{\mathrm{top}}\cap\mathcal U_{\mathrm{sm}}$, whilst $K15n77799$ and $K15n115646$ lie outside $\mathcal U_{\mathrm{sm}}$~\cite[Tables~1 and~2]{dg}. Thus Proposition~\ref{prop:dg} rules out topological and hence smooth sliceness of all seven. Conversely, every ribbon knot is smoothly slice.
\end{proof}

\subsection{Comparison with Sano and Grlj}\label{sec:comparison}
Sano~\cite{sanoe,sano} showed that for a smoothly slice knot the Khovanov homology of the unknot splits off compatibly with the dot action and his operator $e$. Grlj~\cite{grlj} adds a condition involving the Steenrod square $\mathrm{Sq}^2$~\cite{ls}. Proposition~\ref{prop:dg} rules out topological sliceness for $684$ knots in $\mathcal U_{\mathrm{sm}}$ absent from their published lists. These include $K15n157903$ (Example~\ref{ex:15}), for which both tests are inconclusive~\cite{grljdata}. Conversely, most knots on their lists are topologically slice. The three knots in $\mathcal U_{\mathrm{top}}$ on Sano's list are mutants of ribbon knots~\cite[Table~4]{sano}. Of these, our calculations leave only $19nh_{000760139}$ undecided.

\subsection*{Statement of AI use}
This project began with the author posing the question about whether any of the $24$ potential counterexamples to the slice--ribbon conjecture in~\cite{dg} are indeed slice to GPT-6.3~Astra, after which the AI model autonomously developed the core obstruction in the special case of the six-fold cover. Subsequently, the author iterated with the model to generalise the argument to arbitrary covering degrees and primes, and to apply the obstruction to the rest of the Dunfield--Gong census. The manuscript was initially drafted by GPT-6.3~Astra and heavily edited by the author to improve the exposition and align its conventions and style with existing literature, mainly basing on~\cite{brejevs}. The author takes full responsibility for the mathematical content of the paper.

{\raggedright
\bibliographystyle{amsalpha}
\bibliography{main}}
\end{document}